\documentclass[11pt]{article}
\usepackage{amsmath,amssymb,amsthm,geometry,enumitem}
\usepackage[hidelinks,bookmarks=false]{hyperref}
\newtheorem{theorem}{Theorem}[section]\newtheorem{lemma}[theorem]{Lemma}\newtheorem{proposition}[theorem]{Proposition}\newtheorem{corollary}[theorem]{Corollary}
\theoremstyle{remark}\newtheorem{remark}[theorem]{Remark}
\newcommand{\Sig}{\Sigma}
\theoremstyle{definition}\newtheorem{definition}[theorem]{Definition}
\theoremstyle{remark}
\newcommand{\Sym}{\mathrm{Sym}^2}
\newcommand{\Hess}{\mathrm{Hess}}
\renewcommand{\sec}{\operatorname{sec}}

\title{Rigidity and positive curvature near product metrics on $S^2\times S^2$}
\author{%
	Dmitri~Burago\thanks{Department of Mathematics, The Pennsylvania State University, PA, USA. \texttt{dburago@gmail.com}.}
	\and
	Hongda~Qiu\thanks{School of Mathematics, Georgia Institute of Technology, GA, USA. \texttt{hqiu@gatech.edu}.}
}
\date{November 2026.}
\begin{document}\maketitle
	
	\begin{abstract}
		We study local rigidity of product metrics on $S^2\times S^2$.
		If neither factor admits a nonzero Killing field (``bumpy metrics"), then every sufficiently
		$C^{12}$-close metric of nonnegative sectional curvature is isometric to a
		product. In a classic work \cite[\S1.0]{BDS}, analyticity is crucial. On the other hand, we show that
		the unit round product is the $C^\infty$ limit
		of metrics of positive sectional curvature by extending the Brendle--Hung perturbation argument to a sequence of positively curved metrics converging to the round product metric. In particular, this part can serve as an independent verification of the Brendle---Hung argument.
	\end{abstract}
	
	\section*{Introduction}
	
	Heinz Hopf conjectured that every Riemannian metric on $S^2\times S^2$ has
	a two-plane of nonpositive sectional curvature \cite[\S1.0]{BDS}.
	Bourguignon studied deformations of the round product \cite{B}.
	In the examples he constructed with Deschamps and Sentenac, the curvature
	of each initially mixed plane increases, yet the perturbed metrics still
	have planes of nonpositive curvature \cite{BDS73}. For product metrics
	without nonzero Killing fields, the three authors ruled out real-analytic
	deformations into positive sectional curvature \cite[Theorem~7.8]{BDS}.
	Hsiang and Kleiner ruled out positive sectional curvature on $S^2\times S^2$
	in the presence of a nontrivial isometric $S^1$-action \cite{HK}.
	In the piecewise Euclidean setting, Orshanskiy proved that every
	nonnegatively curved PL manifold homeomorphic to $S^2\times S^2$ is
	isometric to a product of two convex polyhedral spheres \cite{O}.
	Brendle and Hung settled the unrestricted question by constructing a metric
	of positive sectional curvature on $S^2\times S^2$ \cite{BH}.
	In a conversation with the first author, Bruce Kleiner remarked that there
	was no natural reason to expect Hopf's conjecture to hold and likened its
	disproof to ``expelling a ghost.'' As we know now, this is true.
	
	Which product metrics can be approximated by metrics of positive
	sectional curvature? Bourguignon, Deschamps, and Sentenac raised this
	local question in \cite[\S7.2, p.~300]{BDS}. We study it from two opposite perspectives.
	
	In Part~I, we consider the product of two ``bumpy'' spheres. Here we use
	\emph{bumpy} informally for a sphere whose metric admits no nonzero
	Killing vector field. We prove that every sufficiently $C^{12}$-close
	metric of nonnegative sectional curvature is isometric to a product.
	This applies, for example, to the product of two triaxial ellipsoids.
	
	Analyticity in the deformation parameter was crucial to the argument of Bourguignon, Deschamps, and Sentenac [BDS, Theorem 7.8]. Our theorem dispenses with this assumption. How many derivatives of the metric must one control? Here we are still in the dark. Our AI-assisted estimates give the exponent \(12\), but we know of no geometric reason for it. We do not know whether \(C^7\)-closeness suffices. Even worse  for \(C^3\)-closeness.
	
	In Part~II, we show that every $C^\infty$ neighbourhood of the unit round
	product contains a metric of positive sectional curvature. This is done by extending the Brendle and Hung perturbation argument \cite{BH} to positive
	Cheeger parameters tending to zero. Symmetries determine the cross
	terms of the reduced quadratic variation. Two exact curvature
	calculations give positivity of the diagonal profile and vanishing
	on the equatorial torus. Analytic continuation reduces cubic
	nonvanishing to the calculation of Brendle--Hung at parameter one.
	
	\noindent\textbf{Statement of AI usage.} We used two-agent Claude~Max and Astra~6~pro to assist with calculations and editing.
	
	\clearpage
	\renewcommand{\thesection}{\thepart.\arabic{section}}
	\renewcommand{\theHsection}{\thepart.\arabic{section}}
	\part{Local rigidity of products of two bumpy spheres under nonnegative sectional curvature}
	
	\section{Overview}
	
	For products without infinitesimal isometries, Bourguignon, Deschamps
	and Sentenac proved finite-jet rigidity for reduced variations
	satisfying their positivity condition and ruled out
	analytic variations into positive sectional curvature
	\cite[Theorems~7.5 and 7.8]{BDS}. Here the rigidity theorem concerns
	individual metrics in a finite $C^k$ neighbourhood. The proof gives $k=13$, and the interpolation in the last step
	also gives $k=12$. Whether $C^3$ closeness suffices remains open.
	
	\section{Setup and notation}
	
	Let $M=S^2\times S^2$ with a product metric $g_0=g_1\oplus g_2$. Write \(\Sigma_i=(S^2,g_i)\). A tangent $2$-plane is \emph{mixed} if it is spanned by $x\in T\Sigma_1$, $y\in T\Sigma_2$. All mixed planes are flat for $g_0$. Let $Z$ denote the bundle of mixed planes (equivalently pairs of unit vectors $(x,y)$, up to signs). It is a compact $6$-manifold, a $T^2$-bundle over $M$, carrying the Liouville measure.
	
	For a symmetric $2$-tensor $r$, let $F_r=\frac{d}{dt}\big|_{t=0}\sec_{g_0+tr}\big|_Z$.
	For first variations of mixed curvature see \cite[\S3]{BDS} and
	\cite[\S4]{St}. Since the curvature terms drop out for mixed pairs in a product,
	\begin{equation}\label{eq:F}
		F_r(x,y)=\nabla^2_{x,y}r(x,y)-\tfrac12\nabla^2_{x,x}r(y,y)-\tfrac12\nabla^2_{y,y}r(x,x).
	\end{equation}
	If $\gamma_1,\gamma_2$ are geodesics with $\gamma_1'(0)=x$, $\gamma_2'(0)=y$, then
	\begin{equation}\label{eq:Fgeod}
		F_r=\Bigl[\partial_t\partial_s\,r(\gamma_1',\gamma_2')-\tfrac12\partial_t^2\,r(y,y)-\tfrac12\partial_s^2\,r(x,x)\Bigr]_{t=s=0},
	\end{equation}
	where $r$ is evaluated at $(\gamma_1(t),\gamma_2(s))$ and $y$, $x$ are parallel along the respective geodesics.
	
	\begin{definition}[Flat tori and torus integrals]
		For closed geodesics $\gamma_i\subset\Sigma_i$, the surface $T=\gamma_1\times\gamma_2$ is a flat totally geodesic torus, and its tangent planes form a $2$-torus $\hat T\subset Z$.
	\end{definition}
	
	\begin{lemma}[Torus identity]\label{lem:torus}
		For every symmetric $2$-tensor $r$ and every flat torus $T=\gamma_1\times\gamma_2$, $\int_{\hat T}F_r=0$. Also $\int_Z F_r=0$ for the Liouville measure.
	\end{lemma}
	\begin{proof}
		By \eqref{eq:Fgeod}, on $\hat T$ each term of $F_r$ is a second derivative along the flat coordinates $(t,s)$ of a periodic function. The Liouville identity follows by averaging over fibre circles; each term becomes a divergence on one factor (Step~1 below).
	\end{proof}
	
	\section{Rigidity near products without Killing fields}
	
	\begin{theorem}\label{thm:KF}
		Let $g_0=g_1\oplus g_2$ on $S^2\times S^2$, where each $g_i$ has no nonzero Killing fields. There exist $\varepsilon>0$ and an integer $k$ ($k=12$ suffices) such that every smooth metric $g$ with $\sec_g\ge0$ and $\|g-g_0\|_{C^k}<\varepsilon$ is isometric to a product metric. In particular no metric with $\sec>0$ lies in this neighbourhood; this applies to $E\times E$ with $E$ a triaxial ellipsoid.
	\end{theorem}
	
	\subsection{Proof}
	Let \(g'=g'_1\oplus g'_2\) be the product metric obtained in Step 5. Throughout the proof, \(F_r\) denotes the first variation at \(g'\). Write $r=b\oplus c\oplus a$ ($b=r_{11}$, $a=r_{22}$, $c$ mixed). On each factor let $S$ be the symmetrized covariant derivative on $1$-forms and $S^*=-\operatorname{div}$.
	
	\subsubsection*{Step 1: an exact integral identity}
	For a product, $R(x,y)y=R(x,y)x=0$ for mixed pairs, so all curvature terms drop out of the first variation and
	\[
	F_r(x,y)=\Big[\nabla^2_{x,y}r(x,y)-\tfrac12\nabla^2_{x,x}r(y,y)-\tfrac12\nabla^2_{y,y}r(x,x)\Big].
	\]
	Average over the fibre circles, using that the mean of $x\otimes x$ over the unit circle is \(\tfrac12(g'_1)^{-1}\). Each term becomes a divergence on one factor: a multiple of $\Delta_1\operatorname{tr}_2 r$, of $\Delta_2\operatorname{tr}_1 r$, or of $\operatorname{div}_1\operatorname{div}_2 c$. Hence, for every $r$,
	\[
	\int_Z F_r=0.
	\]
	
	\subsubsection*{Step 2: bounds from nonnegative curvature}
	Use the normalization of Step~5 and write the pulled-back metric as
	$g'+r$. In this section $Z$ and its Liouville measure are taken with
	respect to $g'$. All estimates have uniform constants for $g'$ near
	$g_0$ in the norms used below. Since mixed planes are flat for $g'$,
	the curvature expansion on $Z$ gives
	\[
	|\sec_{g'+r}-F_r|
	\le C\bigl(|r|^2+|\nabla r|^2+|r|\,|\nabla^2r|\bigr).
	\]
	Indeed the curvature numerator contains a linear term in $\nabla^2r$
	and a quadratic term in $\nabla r$ with bounded coefficients. The
	change in the area denominator contributes a product of $O(|r|)$
	with the linear numerator. Nonnegative curvature therefore bounds
	$(F_r)^-$ by the right-hand side. Integrating over $Z$ and using Step~1
	to equate the integrals of the positive and negative parts gives
	\[
	\|F_r\|_{L^1(Z)}\le C\|r\|_{H^2}^2,\qquad
	\|F_r\|_{L^\infty(Z)}\le C\|r\|_{C^2}.
	\]
	
	\subsubsection*{Step 3: the kernel of $F$}
	\begin{lemma}\label{lem:kernelKF}
		$F_r\equiv0$ on $Z$ if and only if $r=k_1\oplus k_2+\mathcal L_Xg'$, where $k_1\oplus k_2$ is a product deformation and $X$ is a vector field.
	\end{lemma}
	\begin{proof}
		In the decomposition $r=(b,c,a)$ the equation $F_r=0$ reads
		\[
		(S_1\otimes S_2)\,c=\tfrac12(\Hess_1\otimes1)\,a+\tfrac12(1\otimes\Hess_2)\,b. \tag{$*$}
		\]
		On each factor:
		(i) $S$ is injective (no Killing fields);
		(ii) $\Omega^1=dC^\infty\oplus\star dC^\infty$, since $H^1(S^2)=0$;
		(iii) $\operatorname{im}(S d)\cap\operatorname{im}(S\star d)=0$: $S(df-\star dh)=0$ forces $df=\star dh$ by (i), so $f$ is harmonic, hence constant.
		On each factor, let $C^\infty_0$ denote the space of smooth functions
		of mean zero with respect to its Riemannian area measure. The space
		of smooth symmetric $2$-tensors $\Sym$ then decomposes as $A\oplus B\oplus W$,
		where
		\[
		A=\Hess(C^\infty_0),\qquad B=S\star d(C^\infty_0),\qquad W=\ker S^*.
		\]
		Here $W$ is the $L^2$-orthogonal complement of $\operatorname{im}S$
		\cite{BE}.
		
		\emph{Gauge.} Let $X_1,X_2$ be the components of the one-form
		$g'(X,\cdot)$ along the first and second factors, respectively.
		The mixed component of $\mathcal L_Xg'$ is
		$(d_1\otimes 1)X_2+(1\otimes d_2)X_1$.
		By the Hodge decomposition on each factor, we can choose $X$ so that
		subtracting $\mathcal L_Xg'$ removes the $d\otimes d$,
		$d\otimes\star d$, and $\star d\otimes d$ components of $c$.
		Thus $c=(\star d_1\otimes\star d_2)\chi$ for a smooth function
		$\chi$ on $M$.
		
		
		\emph{$c=0$.} The left side of $(*)$ then lies in $B_1\otimes B_2$, which the right side never reaches. So $(S\star d\otimes S\star d)\chi=0$, and $c=0$ by (i).
		
		\emph{Non-Hessian parts.} Comparing the remaining components of $(*)$, the parts of $a$ outside $\operatorname{im}\Hess_2$ are independent of the $\Sigma_1$-variable, and similarly for $b$; these are product deformations.
		
		\emph{Hessian parts.} Write $a_H=\Hess_2\theta$, $b_H=\Hess_1\eta$. Then the equation $(*)$ becomes $(\Hess_1\otimes\Hess_2)(\theta+\eta)=0$, so $\theta+\eta=f_1+f_2$ with $f_i$ functions on $\Sigma_i$. This is exactly the gauge term with $X=\tfrac12(\nabla_1\eta,\nabla_2\theta)$.
	\end{proof}
	
	\subsubsection*{Step 4: a linear estimate in $L^2$ without loss}
	There is a linear map $\Phi$ on $\operatorname{im}F$ with $F(\Phi(F_r))=F_r$ and
	\[
	\|\Phi(F_r)\|_{L^2}\le C\,\|F_r\|_{L^2(Z)} .
	\]
	Then $r-\Phi(F_r)\in\ker F$, which is described by Lemma~\ref{lem:kernelKF}.
	
	\begin{enumerate}
		\item \emph{Factor facts.} $S:H^{t+1}(\Omega^1)\to H^t(\Sym)$ is injective with closed range; $\Sym=A\oplus B\oplus W$ as above, with all projections bounded on every $H^t$; $\Hess$ and $S\star d$ are injective on mean-zero functions with $\|f\|_{H^{t+2}}\le C\|\Hess f\|_{H^t}$, and likewise for $S\star d$.
		\item \emph{On $M$.} $\Sym T^*\Sigma_1\otimes\Sym T^*\Sigma_2=\bigoplus X\otimes Y$ over $X\in\{A_1,B_1,W_1\}$, $Y\in\{A_2,B_2,W_2\}$. The projections are bounded by the corresponding factor estimates.
		For example, recover the $1$-form in the range of $S$ by
		$(S^*S)^{-1}S^*$, and then take its exact and coexact parts by Hodge
		projection. Acting in one factor preserves the estimates for
		derivatives in the other factor.
		\item \emph{Definition of $\Phi(F)=(b,c,a)$.}
		$c=(\star d_1\otimes\star d_2)\chi$ with $\chi=(S\star d\otimes S\star d)^{-1}\pi_{B_1\otimes B_2}F$;
		$a=-2(\Hess_1^{-1}\otimes1)\,\pi_{A_1\otimes(B_2\oplus W_2)}F+(1\otimes\Hess_2)\theta$ with $\theta=-2(\Hess_1\otimes\Hess_2)^{-1}\pi_{A_1\otimes A_2}F$;
		$b=-2(1\otimes\Hess_2^{-1})\,\pi_{(B_1\oplus W_1)\otimes A_2}F$.
		For $F$ in the image the remaining components ($W\otimes B$, $B\otimes W$, $W\otimes W$) vanish, so $F(\Phi(F))=F$ component by component.
		\item Each map in (3) is a bounded projection followed by an inverse that gains derivatives in one or both factors, so $\Phi$ is bounded $L^2\to L^2$ (indeed $H^s\to H^s$ for every $s$).
	\end{enumerate}
	
	\subsubsection*{Step 5: slice and conclusion}
	\emph{(a) Slice.}
	We use a divergence slice adapted to product deformations.
	For the general metric slice and the underlying orthogonal
	decomposition, see \cite{Eb,BE}.
	Let $P$ be the space of product deformations, and let $V$ be the fixed
	$L^2(g_0)$-orthogonal complement of the product vector fields. Write
	$\Pi_V$ for its projection. For a product metric $g'$, write
	$\pi_P^{g'}$ for the projection obtained by averaging the diagonal
	blocks over the opposite factors. Let $\delta_{g'}^\sharp$ be minus
	divergence with its index raised by $g'$. We solve the two equations
	with targets in fixed spaces
	\[
	\Pi_V\delta_{g'}^\sharp r=0,\qquad
	\pi_P^{g'}r=0,\qquad
	r=\phi_X^*g-g',\qquad g'=g_0+p,
	\]
	where $X\in V\cap H^{s+1}$, $p\in P\cap H^s$, and
	$\phi_X(q)=\exp_q^{g_0}X(q)$ is the pointwise exponential chart for
	diffeomorphisms. The equation map takes values in
	$(V\cap H^{s-1})\times(P\cap H^s)$ and is $C^1$ for $g$ in a
	$C^{s+3}$ neighborhood of $g_0$, by Sobolev multiplication and
	composition in this chart.
	
	The linearization has second component $-p$ since
	$\pi_P^{g_0}\mathcal L_Xg_0=0$ for $X\in V$. Its first component is
	$\delta_{g_0}^\sharp\mathcal L_Xg_0$. The projected contribution from
	$p$ vanishes because $\delta_{g_0}^\sharp p$ is a product vector field.
	The divergence--Lie derivative operator is elliptic and self-adjoint,
	its kernel consists of Killing fields, and it preserves the product
	vector fields and $V$. It is therefore an isomorphism from
	$V\cap H^{s+1}$ to $V\cap H^{s-1}$. The implicit function theorem
	gives $X,p$ and $\|r\|_{H^s}\le C\|g-g_0\|_{C^{s+3}}$.
	
	The first equation places $\delta_{g'}^\sharp r$ in the space of
	product vector fields. For every product vector field $Y$,
	\[
	\big\langle\delta_{g'}^\sharp r,Y\big\rangle_{L^2(g')}
	=\tfrac12\big\langle r,\mathcal L_Y g'\big\rangle_{L^2(g')}=0
	\]
	because $\mathcal L_Yg'\in P$ and $\pi_P^{g'}r=0$. Thus the full
	divergence is zero, and the two slice conditions make $r$ orthogonal
	to the kernel of $F$ from Step~3.
	
	\emph{(b) Closing.}
	Step~4 and this orthogonality give
	$\|r\|_{L^2}\le C\|F_r\|_{L^2(Z)}$. The bounds of Step~2 imply
	\[
	\|r\|_{L^2}^2\le C\|F_r\|_{L^\infty(Z)}\|F_r\|_{L^1(Z)}
	\le C\|r\|_{C^2}\|r\|_{H^2}^2.
	\]
	Set $S=10$, $x=\|r\|_{L^2}$ and $y=\|r\|_{H^{10}}$.
	On the four-manifold, $H^5$ embeds in $C^2$. Interpolation between
	$L^2$ and $H^{10}$ bounds the right-hand side by
	$Cx^{21/10}y^{9/10}$. If $x>0$, division by $x^2$ gives
	$1\le Cx^{1/10}y^{9/10}\le Cy$, contradicting smallness.
	Thus $r=0$. The resulting product distributions, pulled back to the
	smooth metric $g$, are parallel and hence smooth by parallel
	transport. They give the smooth product splitting. All constants
	can be taken uniformly for the nearby products $g'$ because the
	factor estimates have a positive spectral gap at the Killing-free
	background. Only low-order factor estimates are needed here.
	They remain uniform when the product metrics from the slice have
	$H^s$ regularity, by the same elliptic estimates at those orders. This proves the $k=12$ bound. The same argument also works
	with $S=9$. Then $\|r\|_{H^5}\|r\|_{H^2}^2\le C\|r\|_{L^2}^2
	\|r\|_{H^9}$ by interpolation, and the slice uses $C^{12}$
	closeness.
	\hfill$\square$
	
	\begin{remark}
		The finite-jet theorem of Bourguignon--Deschamps--Sentenac
		\cite[Theorem~7.5]{BDS} concerns variations, and their Theorem~7.8
		excludes analytic paths into positive curvature. Theorem~\ref{thm:KF}
		gives a neighbourhood statement for individual metrics. The
		mean-zero identity of Lemma~\ref{lem:torus} turns the one-sided
		curvature bound into the $L^1$ estimate used above.
	\end{remark}
	
	\clearpage
	\setcounter{section}{0}
	\part{Metrics of positive sectional curvature on $S^2\times S^2$ arbitrarily $C^k$-close to the round product}
	
	\section{Main statement and reduction}
	\begin{theorem}\label{main}
		There is a sequence of
		smooth metrics of positive sectional curvature on $M=S^2\times S^2$
		converging in $C^\infty$ to the unit round product $g_{\mathrm{round}}$.
	\end{theorem}
	This answers the smooth closure question of Bourguignon, Deschamps, and
	Sentenac for the unit round product \cite[\S7.2, p.~300]{BDS}.
	Whether a real-analytic one-parameter deformation of the round product
	can have positive sectional curvature for all sufficiently small positive
	parameters remains open.
	\begin{lemma}[Reduction] 
		\label{red}
		Let $g_t=\tfrac12g_{\mathrm{std},t}$, where $g_{\mathrm{std},t}$
		is the Cheeger deformation of the unit round product by the
		diagonal $SO(3)$ action. Suppose that for a sequence $t_n\to0$ of
		positive parameters there are smooth tensors $h_n^{(1)},h_n^{(2)},h_n^{(3)}$
		such that
		\[
		g_{t_n}+s h_n^{(1)}+s^2 h_n^{(2)}+s^3 h_n^{(3)}
		\]
		has positive sectional curvature for all sufficiently small nonzero $s$
		of one sign. Then Theorem~\ref{main} holds.
	\end{lemma}
	\begin{proof}
		The family $g_{\mathrm{std},t}$ is smooth at $t=0$ and
		$g_{\mathrm{std},0}=g_{\mathrm{round}}$. For each $n$ choose $s_n$ of
		the allowed sign, within the positivity range, and with
		\[
		0<|s_n|\le
		\min\left(1,\frac{t_n}{1+\sum_{i=1}^3\|h_n^{(i)}\|_{C^n}}\right).
		\]
		After multiplying the perturbed metric by two, its difference from
		$g_{\mathrm{std},t_n}$ is at most $2t_n$ in $C^n$.
		This proves convergence in each fixed $C^k$ norm.
	\end{proof}
	

	Fix $t>0$, write $g=g_t$, and let $\pi=\operatorname{span}(X,Y)$.
	Define $u(\pi,s)$ as the curvature numerator
	$R_{g+s h^{(1)}+s^2h^{(2)}}(X,Y,X,Y)$ divided by
	$|X\wedge Y|_g^2$. This defines a function on the Grassmannian bundle of tangent two-planes. Let \(u^{(0)}(\pi)=u(\pi,0)\) and \(u^{(1)}(\pi)=\partial_s u(\pi,0)\). Let $\mathcal Z$ be the set of zero-curvature planes of $g_t$. Write $e_z=(0,0,1)$ and let
	$\Sig=(e_z^\perp\cap S^2)^2$ be the equatorial torus.
	
	Let \(\Delta_\pm=\{(p,\pm p):p\in S^2\}\) and $M_{\rm generic}=M\setminus(\Delta_+\cup\Delta_-)$. On $M_{\rm generic}$, take
	\[
	q_1=\frac{p_1+p_2}{|p_1+p_2|},\quad
	q_2=\frac{p_2-p_1}{|p_2-p_1|},\quad
	q_3=(p_1\times p_2)/|p_1\times p_2|,
	\]
	and define a frame as
	\[
	\begin{aligned}
		m_1&=(-q_3,\;q_3),&
		m_2&=(-q_3,\;-q_3),\\
		m_3&=(q_3\times p_1,\;q_3\times p_2),&
		m_4&=(-q_3\times p_1,\;q_3\times p_2).
	\end{aligned}
	\]
	At $p\in M_{\rm generic}$, each plane $\pi\subset T_pM$ near the
	unique zero-curvature plane $\operatorname{span}\{m_3,m_4\}$ has a
	unique basis $X,Y$ satisfying
	$X-m_3,Y-m_4\in\operatorname{span}\{m_1,m_2\}$.
	Set $v(\pi,s)=|X\wedge Y|_g^2\,u(\pi,s)$. Let \(V^{(2)}(p)\) and \(V^{(3)}(p)\) denote the coefficients of \(s^2\) and \(s^3\) in the expansion at \(s=0\) of the local minimum of \(v(\pi,s)\) over planes \(\pi\subset T_pM\) near \(\operatorname{span}\{m_3,m_4\}\).
	
	Brendle and Hung \cite{BH} showed the existence of a positively curved metric on $S^2\times S^2$. Specifically, their Theorem~2.12 gives conditions under which \(u(\pi,s)>0\) for every two-plane \(\pi\) and all sufficiently small \(s>0\). In their Proposition~7.1, this criterion is applied to show that their perturbed metrics on \(S^2\times S^2\) have positive sectional curvature for all sufficiently small \(s\) of one sign.
	
	To use Lemma~\ref{red}, we first apply \cite[Theorem~2.12]{BH}, following the proof of \cite[Proposition~7.1]{BH}. We verify that for a sequence of parameters
	$t>0$ tending to zero, the following conditions suffice for the application of \cite[Theorem~2.12 and Proposition~7.1]{BH}:
	\begin{enumerate}[label=(H\arabic*)]
		\item $u^{(0)}\ge\sigma(t)\,d(\cdot,\mathcal Z)^2$ for some $\sigma(t)>0$.
		\item $u^{(1)}|_{\mathcal Z}=0$.
		\item On $M_{\rm generic}$,
		$V^{(2)}\ge\kappa(1-\langle q_3,e_z\rangle^2)$ for some $\kappa>0$,
		and $V^{(2)}=0$ along the generic part of $\Sig$.
		\item For some $(\lambda_c,\lambda_d)$ in the range allowed by (H3),
		$\int_\Sig V^{(3)}\,dA_t\ne0$, where $dA_t$ is the area form induced by $g_t$.
	\end{enumerate}
	For $t=1$, the corresponding statements are
	\cite[Corollary~B.2 and Propositions~5.1, 5.2, and 5.5]{BH}. Specifically, Proposition~5.5 of \cite{BH} gives nonvanishing of the integral $\int_\Sig V^{(3)}\,dA_t$
	for an open dense set of pairs $(\lambda_c,\lambda_d)$ at $t=1$.
	To verify (H4), we need this integral to be nonzero along a
	sequence $t_n\downarrow0$, but for each $t_n$ it suffices to find
	one pair $(\lambda_c,\lambda_d)$ in the range allowed by (H3).
	
	We set up some notations and show sufficiency of (H1)--(H4) in the following section.
	
	\section{Setup and sufficiency of the criterion}
	\label{section:setup}
	\subsection{Setup}
	\paragraph{The metric $g_t$.}
	Fix $t>0$ and write $g=g_t=\tfrac12g_{{\rm std},t}$.
	At a point $(p_1,p_2)\in M_{\rm generic}$, let
	$\theta=\tfrac12\arccos\langle p_1,p_2\rangle$. Then
	\[
	p_1=\cos\theta\,q_1-\sin\theta\,q_2,\qquad
	p_2=\cos\theta\,q_1+\sin\theta\,q_2.
	\]
	The frame $(q_1,q_2,q_3)$ and the angle $\theta$ identify
	$M_{\rm generic}$ with $SO(3)\times(0,\pi/2)$, as in
	\cite[Section~3]{BH}. For $\omega\in\mathbb R^3$, write
	\[
	K_\omega=(\omega\times p_1,\,\omega\times p_2),\qquad
	J_\omega=(\omega\times p_1,\,-\omega\times p_2).
	\]
	Let $E_i=K_{q_i}$ for $i=1,2,3$, and let
	$\sigma_1,\sigma_2,\sigma_3$ be the dual coframe on the $SO(3)$
	factor. In these coordinates,
	\[
	g=a_1\sigma_1^2+a_2\sigma_2^2+a_3\sigma_3^2+d\theta^2,
	\qquad
	a_1=\frac{\sin^2\theta}{1+2t\sin^2\theta},\quad
	a_2=\frac{\cos^2\theta}{1+2t\cos^2\theta},\quad
	a_3=\frac1{1+2t}.
	\]
	At $t=1$ this is the background metric of \cite{BH}.
	The frame introduced in Section~II.1 satisfies
	\[
	m_1=\frac{E_1}{\sin\theta},\qquad
	m_2=\frac{E_2}{\cos\theta},\qquad
	m_3=E_3,\qquad m_4=\partial_\theta.
	\]
	In particular, $|m_3\wedge m_4|_g^2=a_3$.
	
	For the computations below, set $(e_0,e_1,e_2)=(e_x,e_y,e_z)$
	and write $Q_{ij}=\langle q_{i+1},e_j\rangle$ for
	$i,j=0,1,2$. We use
	$\alpha\odot\beta=(\alpha\otimes\beta+\beta\otimes\alpha)/2$,
	and take metric duals with respect to $g$.
	
	\paragraph{Variation of a zero-curvature plane.}
	Fix $p\in M_{\rm generic}$. Following \cite[Section~4]{BH},
	every two-plane in $T_pM$ sufficiently
	close to $\operatorname{span}\{m_3,m_4\}$ has the form
	$\operatorname{span}\{X_z,Y_z\}$ for a unique $z\in\mathbb R^4$,
	where
	\[
	X_z=m_3+z^1m_1+z^3m_2,\qquad
	Y_z=m_4+z^4m_1+z^2m_2,\qquad z\in\mathbb R^4.
	\]
	For a $(0,4)$-tensor $S$ with the curvature symmetries, let
	$P_0S$, $P_1S$, and $P_2S$ denote the value, gradient, and
	Hessian at $z=0$ of the function
	$z\mapsto S(X_z,Y_z,X_z,Y_z)$. In particular,
	$P_0S=S(m_3,m_4,m_3,m_4)$. For a symmetric $2$-tensor $h$,
	write
	\[
	Lh=\left.\frac{d}{ds}\right|_{s=0}R_{g+sh},\qquad
	r(h)=P_1Lh,\qquad H=P_2R_g,\qquad z(h)=-H^{-1}r(h).
	\]
	
	\subsection{Sufficiency of (H1)--(H4)}
	\label{subsection:sufficiency}
	Suppose that (H1)--(H4) hold for this value of $t$.
	As we show in Section~II.3, $\mathcal Z$ is a compact submanifold
	parametrized by triples $([b],p_1,p_2)$, where
	$[b]\in\mathbb{RP}^2$ and $p_1,p_2\in b^\perp\cap S^2$.
	For a unit representative $b$, the corresponding zero plane is
	$\operatorname{span}\{K_b,J_b\}$. Set
	\[
	\rho=1-\langle b,e_z\rangle^2.
	\]
	Over $M_{\rm generic}$ we have $[b]=[q_3]$. The set
	$\{\rho=0\}$ consists precisely of the planes $T_p\Sig$ with
	$p\in\Sig$, including those over $p_2=\pm p_1$. The planes over
	$M_{\rm generic}$ are open and dense in $\mathcal Z$, and the
	tangent planes over $\Sig\cap M_{\rm generic}$ are dense in
	$\{\rho=0\}$.
	
	By (H3), $V^{(2)}$ is nonnegative on $M_{\rm generic}$ and
	vanishes on $\Sig\cap M_{\rm generic}$. Hence $dV^{(2)}$
	also vanishes there. By (H1), (H2), and
	\cite[Theorem~2.11]{BH}, the restriction of $V^{(3)}/a_3$ to
	$\Sig\cap M_{\rm generic}$ extends smoothly to $\Sig$, as in
	\cite[Proposition~5.3]{BH}. Here the normalizing factor is
	$|X_0\wedge Y_0|_g^2=a_3$. Since $a_3$ is constant for fixed
	$t$, the same conclusion holds for $V^{(3)}$.
	
	Let $\mu$ be the mean of $V^{(3)}$ on $\Sig$ with respect to
	the area measure of $g|_\Sig$. By (H4), $\mu\ne0$. Solve
	\[
	\Delta_\Sig\chi=V^{(3)}-\mu
	\]
	and extend $\chi$ smoothly to $M$. Since $\Sig$ is flat and
	totally geodesic, the conformal variation formula gives
	\[
	P_0L(\chi g)=-\frac{a_3}{2}\Delta_\Sig\chi
	\]
	on $\Sig\cap M_{\rm generic}$. Thus, on adding $s^3h^{(3)}$
	to the metric, with $h^{(3)}=2(1+2t)\chi g$, the reduced cubic
	coefficient on $\Sig\cap M_{\rm generic}$ becomes
	\[
	\widetilde V^{(3)}
	=V^{(3)}+P_0L(h^{(3)})
	=V^{(3)}-\Delta_\Sig\chi
	=\mu.
	\]
	
	If $\mu<0$, reverse the sign of the parameter before applying
	\cite[Theorem~2.12]{BH}. As in \cite[Proposition~7.1]{BH},
	the theorem applied with the function $\rho$ above gives
	positive sectional curvature for
	\[
	g+s h^{(1)}+s^2h^{(2)}+s^3h^{(3)}
	\]
	whenever $|s|$ is sufficiently small and $s\mu>0$.
	By Lemma~\ref{red}, it remains to verify (H1)--(H4) for a
	sequence of positive Cheeger parameters tending to zero. Sections~II.3--II.6 are devoted to verification of (H1)--(H4), respectively. Section~II.7 gives two curvature
	calculations used in the proof of (H3).
	
	\section{(H1): the lower bound for $u^{(0)}$ for every $t>0$}
	Ziller \cite[Prop.~1.3]{Z} states, for every $t>0$ and every $g_{\rm std}$-orthonormal $V,W$,
	\[
	\kappa_c(t)=R_{g_{\rm std}}(V,W,V,W)+\tfrac{t^3}{4}\|[PV_{\mathfrak m},PW_{\mathfrak m}]\|_Q^2+z(V,W,t),\qquad z\ge0,
	\]
	Here $\kappa_c(t)$ is the curvature numerator in the \emph{unscaled}
	metric $g_{\rm std,t}$, and the squared area of the reparametrized
	pair in that metric is
	\[
	t^2\|[PV_{\mathfrak m},PW_{\mathfrak m}]\|_Q^2
	+t\bigl(\|PV_{\mathfrak m}\|_Q^2+\|PW_{\mathfrak m}\|_Q^2\bigr)+1.
	\]
	It is bounded above and below for fixed $t$. The background used in
	subsequent curvature variations is $g_t=\tfrac12 g_{\rm std,t}$.
	Its curvature numerator is half the unscaled numerator and its
	sectional curvature is twice the unscaled sectional curvature.
	
	\begin{proposition}[{\cite[Prop.~B.1]{BH}} for general $t$] 
		If $\kappa_c(t)<\varepsilon^2$, then $\mathrm{span}\{V,W\}$ lies within distance $C(t)\varepsilon$ of $\mathcal Z$, with $C(t)=O(t^{-3/2})$ as $t\to0$.
	\end{proposition}
	\begin{proof}
		The proof of \cite[Proposition~B.1]{BH} uses two estimates. First, $|\xi_1\wedge\eta_1|^2+|\xi_2\wedge\eta_2|^2\le C\varepsilon^2$, which follows from $R_{g_{\rm std}}\le\kappa_c$ and is independent of $t$. Second, $|(p_1\wedge\xi_1+p_2\wedge\xi_2)\wedge(p_1\wedge\eta_1+p_2\wedge\eta_2)|\le C\varepsilon$, which follows from $\tfrac{t^3}{4}\|[\cdot,\cdot]\|^2\le\varepsilon^2$; for general $t$ the constant becomes $Ct^{-3/2}$. The identity $Q(P\xi_{\mathfrak m},\alpha_k)=\langle p_1\wedge\xi_1+p_2\wedge\xi_2,a_k\rangle$ does not involve $t$. The remaining linear algebra (normalising $\langle\xi_2,\eta_2\rangle=0$ and $|\xi_2|\le|\eta_2|$, deducing $|\xi_2|,|\eta_1|\le C\varepsilon$, and setting $b=p_1\wedge\xi_1/|p_1\wedge\xi_1|$) uses only these two estimates and orthonormality.
	\end{proof}
	
	\begin{corollary}[{\cite[Cor.~B.2]{BH}} for general $t$] 
		$u^{(0)}\ge\sigma(t)\,d(\cdot,\mathcal Z)^2$ with $\sigma(t)>0$.
	\end{corollary}
	\begin{proof}
		In the Cheeger-reparametrized curvature formula, vanishing first
		requires vanishing round curvature and bracket. A round flat
		plane is the sum of one line in each factor, say spanned by
		$(x,0)$ and $(0,y)$. Its two bracket inputs have axes
		$p_1\times x$ and $p_2\times y$. Their bracket vanishes exactly
		when their lines agree, giving the common unoriented normal
		$b$. Conversely, for such a mixed pair the exterior derivative
		of the dual of every diagonal generator is zero, because its
		dual for the round product is a sum of pullbacks from the
		factors. Hence the curvature formula vanishes. The resulting
		plane is invariant under $C_t$: it is spanned by $K_b,J_b$,
		with $C_tK_b=(1+2t)^{-1}K_b$ and $C_tJ_b=J_b$, since $J_b$
		is horizontal. This works at all base points, including
		$\Delta_\pm$.
		
		The space of triples $(b,p_1,p_2)$ with $b\in\mathbb{RP}^2$
		and $p_i\in b^\perp\cap S^2$ parametrizes the full zero set
		analytically. The inverse recovers the line $b$ from either
		rank-one factor projection of the plane. Thus $\mathcal Z$ is
		a compact analytic submanifold. The proposition, together with
		the squared-area bounds and bounded distortion under the
		smooth map induced by $C_t$ at each fixed $t$, gives (H1).
	\end{proof}
	
	\section{(H2): first order}
	\textbf{First-order perturbation.} We take
	\[
	h_a^{(1)}=A(\theta)\,E_1^\flat\odot K_{e_x}^\flat+B(\theta)\,E_2^\flat\odot J_{e_x}^\flat,\qquad
	\boxed{A=\cos\theta\,(\cos2\theta-3),\quad B=6\sin^3\theta,}
	\]
	and its mirror $h_b^{(1)}=A(\tfrac\pi2-\theta)E_2^\flat\odot K_{e_y}^\flat+B(\tfrac\pi2-\theta)E_1^\flat\odot J_{e_y}^\flat$. Together with $h_c^{(1)}=K_{e_z}^\flat\odot K_{e_z}^\flat$ and $h_d^{(1)}=K_{e_x}^\flat\odot J_{e_z}^\flat$ we set $h^{(1)}=h_a+h_b+\lambda_ch_c+\lambda_dh_d$.
	
	Since $E_1=K_{q_1}$ with $2\cos\theta\,q_1=p_1+p_2$, we have $A\,E_1^\flat=(\cos2\theta-3)\tfrac12K^\flat_{p_1+p_2}$, and similarly $B\,E_2^\flat=6\sin^2\theta\cdot\tfrac12K^\flat_{p_2-p_1}$ with $2\sin^2\theta=1-\cos2\theta$. Explicitly,
	\[
	h_a^{(1)}=\tfrac12(\cos2\theta-3)\,K^\flat_{p_1+p_2}\odot K^\flat_{e_x}+\tfrac32(1-\cos2\theta)\,K^\flat_{p_2-p_1}\odot J^\flat_{e_x},
	\]
	and $h_b^{(1)}$ is obtained by $p_1+p_2\leftrightarrow p_2-p_1$, $e_x\to e_y$, $\cos2\theta\to-\cos2\theta$. These are exactly the same forms as in \cite{BH} with other polynomial coefficients in $\cos2\theta=\langle p_1,p_2\rangle$, so $h_a$ and $h_b$ are globally smooth.

	\paragraph{First-order vanishing.} The choice
	$h_d^{(1)}=K_{e_x}^\flat\odot J_{e_z}^\flat$ agrees with
	\cite[v2, Section~5]{BH}. For each great circle $\Gamma$, the
	reflection in its plane acts diagonally as an isometry of every
	$g_t$. Its fixed torus $\Gamma\times\Gamma$ is totally geodesic.
	The induced metric on the torus has constant coefficients,
	$a_3\,d\phi^2+d\theta^2$, in the angular coordinates used here.
	Thus $m_3,m_4$ are parallel along its generic part. There,
	\[
	P_0Lh=m_3m_4\bigl(h(m_3,m_4)\bigr)
	-\tfrac12m_3^2\bigl(h(m_4,m_4)\bigr)
	-\tfrac12m_4^2\bigl(h(m_3,m_3)\bigr).
	\]
	Both $h_a$ and $h_b$ restrict to zero on the torus, since $E_1,E_2$
	are orthogonal to it. The restrictions of $h_c,h_d$ have constant
	components in $m_3,m_4$. This follows from the identities for
	$K_\omega^\flat,J_\omega^\flat$ in \cite[Proposition~5.1]{BH}, with
	$a_3$ replacing $1/3$, because $q_3$ is constant along the torus.
	Therefore $P_0Lh^{(1)}=0$ on the generic zero planes. By density
	in $\mathcal Z$, the normalized first variation vanishes on all of
	$\mathcal Z$.
	
	\section{The quadratic coefficient}\label{sec:second}
	
	Write $V_{ij}$ for the quadratic blocks, with each off-diagonal
	block counted twice as in \cite[Section~5]{BH}. The uncorrected
	contribution for a first-order tensor $h$ is
	$P_0Q(h,h)-\frac12r(h)^TH^{-1}r(h)$. A second-order tensor adds
	$P_0Lh^{(2)}$.
	
	\paragraph{Extension at the exceptional circles.}
	For $t>0$ the normalized reduced second coefficient is analytic
	on all of $\mathcal Z$ and locally jointly analytic in $t$.
	Minimize in analytic transverse charts by the implicit function
	theorem, using the positive normal Hessian from (H1). The Hessian
	of $u^{(0)}$ and the differential of $u^{(1)}$ descend to the
	normal quotient, so the quadratic critical value is independent
	of the transverse chart. On the generic part it is $V^{(2)}/a_3$,
	where $a_3$ is the squared background area of the zero-plane frame.
	This applies to each polarized block, also when the axes in
	the tensors vary arbitrarily. Thus their polynomial coefficients
	in the axes extend analytically through the exceptional circles.
	
	\paragraph{Point symmetries.}
	Let $A$ rotate by $\pi$ about $q_1$, and let $S$ interchange the
	factors. The isometry $SA$ fixes the generic point. Its signs on
	$(m_1,m_2,m_3,m_4)$ are $(+,-,-,+)$. In the tilt coordinates of
	\cite[(9)]{BH} it acts by $(-,-,+,+)$, so $H$ has the two stated
	blocks. On $h_a,h_b,h_c,h_d$ the isometry applies $A$ to all
	fixed axes, with additional signs $+,-,+,-$, respectively.
	For this purpose the two axes of $h_d$ can vary independently.
	Reflection in $q_3^\perp$ applies that reflection to the fixed
	axes with no additional signs. The axial sign in each generator
	is canceled by the axial sign of its companion factor.
	
	If all the axes are tangent to $q_3^\perp$, the first-order
	tensors are invariant under this reflection and vanish on
	restriction to $(q_3^\perp\cap S^2)^2$. The fixed torus remains
	flat and totally geodesic, and the derivative with respect to
	plane tilt vanishes by symmetry. Hence all-tangential terms
	in the uncorrected blocks vanish. Reflection also rules out
	an odd number of $q_3$ indices.
	
	\subsection{The positive diagonal blocks}
	
	The uncorrected $aa$ block is therefore $q(\theta,t)Q_{20}^2$.
	Antipodal reflection of the second factor exchanges $h_a$ and
	$h_b$ up to an overall sign with matching axes. Thus the $bb$
	block is $q(\pi/2-\theta,t)Q_{21}^2$. In the $ab$ block the only
	possible monomial is $Q_{20}Q_{21}$. It is even under $A$, whereas
	the block is odd under $SA$. Hence $V_{ab}=0$ with
	$h^{(2)}_{ab}=0$.
	
	\begin{lemma}\label{diag}
		The profile $q$ extends analytically at $t=0$ on the closed
		$\theta$ interval. At $t=0$, with $w=\cos(2\theta)$,
		\[
		q(\theta,0)=\tfrac12(4w^4-18w^3+19w^2+6w-9).
		\]
	\end{lemma}
	\begin{proof}
		Take the axis of $h_a$ to be $q_3$. Then $r$ lies in the first
		block by the $SA$ symmetry. Write $B_a$ for this Hessian block,
		$D_a=\det B_a$, $N_a=r_a^T\operatorname{adj}(B_a)r_a$, and
		$Q_a=P_0Q(h_a,h_a)$. The exact calculation in
		Section~\ref{sec:certificate} gives
		\begin{align*}
			D_a&=16(1+w)t^3+O(t^4),\\
			N_a&=(128-224w^2+32w^3+96w^4-32w^5)t^3+O(t^4),\\
			Q_a(\theta,0)&=w^4-5w^3+\tfrac{13}{2}w^2-w-\tfrac12 .
		\end{align*}
		Substitution in $q=Q_a-N_a/(2D_a)$ gives the formula on the
		open interval.
		
		The frame extends analytically with $\mathbf q$ fixed. At
		$\theta=\pi/2$ rotate $q_3$ about $q_2$ at the fixed base point.
		This gives the tilt direction $(1,-1)$ in the first block
		tangent to the family of zero planes. Thus $D_a=0$ there, and
		$r_a$ annihilates the direction because the first variation is
		zero on all zero planes by (H2). Consequently $N_a=0$ there
		as well. Both scalars are even about $\pi/2$ by the coordinate
		change $(q_1,q_3,\theta)\mapsto(-q_1,-q_3,\pi-\theta)$ and
		rotation covariance. The test axis changes sign, which has no
		effect on the quadratic expression. Both scalars therefore have
		a factor $\cos^2\theta$ at this endpoint. The exact expansion
		also gives a factor $t^3$. After division by $t^3\cos^2\theta$,
		the term \(D_a/(t^3\cos^2\theta)\) has limiting value $32$ at $t=0$. At $\theta=0$ one can
		divide by $t^3$ alone. This proves joint extension at both ends.
	\end{proof}
	
	Put $\delta(t)=\frac2\pi\int_0^{\pi/2}q(\theta,t)\,d\theta$.
	The mean of the displayed polynomial is $1$, so $\delta(t)>0$
	for small positive $t$. Choose
	$h^{(2)}_{aa}=f K_{e_x}^\flat\odot K_{e_x}^\flat$ where
	$f''=2a_3^{-2}(q-\delta)$ and $f'(0)=0$. The mean condition
	gives $f'(\pi/2)=0$. The reflection symmetries make $q$ even
	about both endpoints, so $f$ is analytic as a function of
	$\cos2\theta$. Reflect the profile for $bb$. Formula (H2) gives
	$V_{aa}+V_{bb}=\delta(t)\rho$.
	
	\subsection{The even blocks}
	
	Choose $h^{(2)}_{cc}=g(K_{e_z},K_{e_z})K_{e_z}^\flat\odot
	K_{e_z}^\flat$. The resulting two-jet is that of the circle
	Cheeger deformation by $K_{e_z}$ with parameter $-s$.
	On each great-circle product torus the generator's dual
	restricts to a parallel form. Its exterior derivative
	vanishes on the tangent plane and the circle bracket is zero.
	By \cite[Proposition~1.3]{Z} the reparametrized plane stays flat.
	Since the metric on the Cheeger side has nonnegative
	curvature, its locally minimized coefficient is $V_{cc}=0$.
	
	Set $h^{(2)}_{ac}=h^{(2)}_{bc}=0$. The equatorial reflection
	fixes all of $h_a,h_b,h_c$. The first two restrict to zero on
	$\Sig$ and $h_c$ has constant components in its flat frame.
	Thus every linear combination of these perturbations preserves
	a flat totally geodesic $\Sig$. In particular $V_{ac}=V_{bc}=0$
	on the lifted torus. The blocks are even under the reflection,
	which acts by minus the identity in the two normal directions
	of the lifted torus in $\mathcal Z$. Therefore
	$|V_{ac}|+|V_{bc}|\le C(t)\rho$.
	
	Take
	\[
	h^{(2)}_{dd}=\frac{g(J_{e_x},J_{e_x})}{4(1+2t)}
	J_{e_z}^\flat\odot J_{e_z}^\flat .
	\]
	On $\Sig$, $V_{dd}$ is quadratic in the two tangential components
	of the $K$-axis. The $SA$ symmetry removes their cross term.
	The antipodal map on the second factor exchanges the two axis
	tests and sends $\theta$ to $\pi/2-\theta$. It suffices to test
	$K$ along $q_2$ and $J$ along $q_3$, for which $r$ is in the
	first block by the $SA$ symmetry. Section~\ref{sec:certificate}
	verifies $V_{dd}=0$ in this test for all $t>0$. The block is
	equatorial reflection invariant, hence $|V_{dd}|\le C(t)\rho$
	by the same argument as for $ac,bc$.
	
	\subsection{The odd blocks}
	
	For $ad,bd$ the uncorrected coefficient is trilinear in the
	fixed axes. For $cd$ it is linear in the $K$-axis of $h_d$
	and cubic in the shared $e_z$ axis. The point symmetries give
	the possible monomials
	\begin{align*}
		ad:\quad &Q_{10}Q_{20}Q_{22},\quad Q_{12}Q_{20}^2,\\
		bd:\quad &Q_{00}Q_{21}Q_{22},\quad Q_{01}Q_{20}Q_{22},
		\quad Q_{02}Q_{20}Q_{21},\\
		cd:\quad &Q_{00}Q_{12}Q_{22}^2,\quad Q_{02}Q_{10}Q_{22}^2,
		\quad Q_{02}Q_{12}Q_{20}Q_{22}.
	\end{align*}
	Indeed the trilinear terms must have two normal components.
	Under $SA$, $ad$ is odd and $bd$ even, leaving the tangential
	index $q_2$ and $q_1$, respectively. The $cd$ block is odd
	under $SA$. This rules out four normal components and leaves
	one $q_1$ and one $q_2$ in each term with two normal components.
	
	For each monomial $M$ write it as $M_0Q_{2i}Q_{2j}$ and use the
	tensor $G(\theta)M_0K_{e_i}^\flat\odot K_{e_j}^\flat$.
	Take $M_0=Q_{10},Q_{12}$ for $ad$, $Q_{00},Q_{01},Q_{02}$
	for $bd$, and $Q_{00}Q_{12},Q_{02}Q_{10},Q_{02}Q_{12}$ for $cd$,
	in the orders above. The indices $0,1,2$ correspond to $x,y,z$.
	By (H2) the contribution is $-\tfrac12a_3^2G''M$.
	For the source coefficient $g_M(\theta,t)$ solve
	$G''=2a_3^{-2}g_M$.
	
	These profiles are analytic up to the endpoints for $t>0$
	by the extension at the beginning of the section. The two
	coordinate changes
	\[
	(q_1,q_2,q_3,\theta)\mapsto(q_1,-q_2,-q_3,-\theta),\qquad
	(q_1,q_2,q_3,\theta)\mapsto(-q_1,q_2,-q_3,\pi-\theta)
	\]
	fix $(p_1,p_2)$ and negate all four frame vectors. Thus a
	source coefficient has the parity of its accompanying
	monomial. The $ad$ profiles are odd at $0$ and even at
	$\pi/2$, the $bd$ profiles even at $0$ and odd at $\pi/2$,
	and the $cd$ profiles odd at both ends.
	Impose a zero value at an odd endpoint and a zero first
	derivative at an even endpoint. These two conditions fix
	the double primitive and give it the source parities.
	Dividing $G$ by $\sin\theta$, $\cos\theta$, or
	$\sin\theta\cos\theta$, respectively, gives a function
	analytic in $\cos2\theta$. The remaining sine and cosine
	factors multiply $M_0$ into components of $p_2-p_1$ and
	$p_1+p_2$, so the corrections extend globally and are locally
	jointly analytic in $t>0$.
	
	The full expression is now
	\[
	V^{(2)}=\delta(t)\rho+2\lambda_c(V_{ac}+V_{bc})
	+\lambda_d^2V_{dd}.
	\]
	Thus (H3) holds for all sufficiently small $\lambda_c,\lambda_d$
	at each sufficiently small fixed $t>0$.
	
	\section{Nonvanishing of the cubic integral}
	
	The coefficient of $\lambda_c\lambda_d^2$ uses only the $c,d$
	first-order tensors and the $cc,cd,dd$ second-order tensors.
	This follows from the parameter degrees in the cubic critical
	value formula \cite[Lemma~4.2]{BH}. This restricted family is defined
	for all $t>0$. Its quadratic coefficient on $\mathcal Z$ is
	$O(\rho)$, so that coefficient and its differential vanish along
	the lifted torus $\Sig$.
	
	Let $\widehat\Sig$ be the lift of $\Sig$ into $\mathcal Z$.
	Since $\rho$ is the squared length of the component of a
	unit normal $b$ orthogonal to $e_z$, it vanishes to second
	order along $\widehat\Sig$. Thus the restricted family's
	bound $V^{(2)}=O(\rho)$ implies $V^{(2)}=dV^{(2)}=0$ there
	for the analytic extension of the second coefficient.
	
	Fix any $t_*>0$. In analytic coordinates in the plane
	Grassmannian adapted to $\mathcal Z$, solve the normal critical-point equation for the normalized curvature numerator of this restricted family by the analytic implicit
	function theorem near $s=0$ and $t=t_*$. Its derivative in
	the normal variables is the positive normal Hessian from
	(H1). The coefficient of $s^3$ in this critical value is
	analytic in the remaining variables and parameters.
	On the generic part of $\widehat\Sig$, the hypotheses of
	\cite[Proposition~2.9]{BH} hold by the preceding vanishing.
	That proposition identifies this coefficient with
	$V^{(3)}/\Upsilon(t,y,0)$ in the generic vertical frame,
	where
	\[
	\Upsilon(t,y,0)=|m_3\wedge m_4|^2_{g_t}=a_3(t).
	\]
	Thus the local analytic representatives agree on the dense
	generic part of $\widehat\Sig$ and glue across the exceptional
	circles. The induced area density $dA_t$ on the fixed compact
	torus is analytic in $t$. Using a finite cover of the torus
	and locally uniform power series in the parameter gives
	analyticity of the integral, and hence of
	\[
	I(t)=[\lambda_c\lambda_d^2]\int_{\Sig}V^{(3)}(t)\,dA_t .
	\]
	Here $[\lambda_c\lambda_d^2]$ denotes the coefficient of
	$\lambda_c\lambda_d^2$ in the integral, viewed as a polynomial in
	$\lambda_c,\lambda_d$.
	
	At $t=1$ the background and the $c,d,cc,dd$ tensors agree
	with \cite{BH}. In the order of the three $cd$ monomials in
	Section~\ref{sec:second}, their actual coefficients of the
	tensor factors $M_0K_{e_i}^\flat\odot K_{e_j}^\flat$ are
	\[
	G_1(\theta)=G_2(\theta)=
	-\tfrac12\sin\theta\cos\theta\,
	B\bigl(\sin(2\theta)/\sqrt3\bigr),\qquad
	G_3(\theta)=\frac{2\sin\theta\cos\theta}{4-\cos^2(2\theta)},
	\]
	where $B(x)=\arctan(x)/x$ and $B(0)=1$. These formulas are
	the expression in \cite[Section~5]{BH} after substituting
	$p_1+p_2=2\cos\theta\,q_1$ and $p_2-p_1=2\sin\theta\,q_2$.
	All three vanish at both endpoints. Their identity
	$V_{cd}=0$ in \cite[Proposition~5.2]{BH} gives the same three
	scalar equations because the monomials are independent.
	Indeed, set $x_i=Q_{i0}$ and $z_i=Q_{i2}$ for $i=0,1,2$.
	Then $x$ and $z$ are orthonormal columns of $Q$. A relation would force the vector of coefficients of
	$x$ to be parallel to $z$ for every generic $z$. Its first
	two components force $A z_1^2=B' z_0^2$ for two constants
	$A,B'$, so both are zero, and then the third constant is
	zero. The endpoint problem for each $G_i$ is unique.
	The $cd$ tensors therefore match exactly at $t=1$.
	In the common numerator and area conventions, \cite[Proposition~5.5]{BH} gives $I(1)=\pi^2/(18\sqrt3)$.
	
	An analytic function nonzero at $1$ cannot vanish on an
	interval of positive parameters near zero. Take $t_n\downarrow0$
	with $I(t_n)\ne0$. At each $t_n$ the cubic integral is a nonzero
	polynomial in $\lambda_c,\lambda_d$, so it is nonzero at some
	choice in the open set allowed by (H3). For each $t_n$, Subsection~\ref{subsection:sufficiency} gives a
	perturbation with positive sectional curvature for all sufficiently
	small nonzero $s$ of one sign. Lemma~\ref{red} then proves
	Theorem~\ref{main}.
	
	
	\section{Exact curvature calculations}\label{sec:certificate}
	
	The companion JavaScript file \texttt{small\_Cheeger\_exact\_check.js}\footnote{See \href{https://github.com/hongdaqiu/Metrics-of-positive-sectional-curvature-on-S-2-times-S-2-arbitrarily-C-k--close-to-the-round-product/blob/eb5a3ae16980af5e9e5369b585456ab54ab1ff2a/small_Cheeger_exact_check.js}{\textit{this GitHub link}}.}
	verifies the two algebraic calculations used above. At a point
	$p$ of either sphere take the stereographic chart
	\[
	(x,y)\longmapsto
	\frac{(1-(x^2+y^2)/4)p+x(q_3\times p)+yq_3}{1+(x^2+y^2)/4}.
	\]
	Write $\bar g$ for the round product matrix, $K$ for the matrix
	of the three diagonal generators, $L=\bar gK$, and $P=K^T\bar gK$.
	Then $g=\frac12(\bar g-tL(I+tP)^{-1}L^T)$.
	The code expands the metric and its spatial derivatives to
	second order and contracts the curvature in the frame of (H2).
	With first-kind Christoffel symbols the formula used is
	\[
	R_{ijkl}=\tfrac12(g_{il,jk}+g_{jk,il}-g_{ik,jl}-g_{jl,ik})
	+g^{ab}(\Gamma_{ila}\Gamma_{jkb}
	-\Gamma_{ika}\Gamma_{jlb}).
	\]
	The angular coefficients are Gaussian dyadic Laurent polynomials
	after $\cos\theta=(z+z^{-1})/2$ and
	$\sin\theta=(z-z^{-1})/(2i)$. Arithmetic on the Laurent
	coefficients is exact.
	
	For the diagonal test the code uses $g+s h_a$, with $q_3=e_x$,
	through order $t^3$. It verifies the vanishing of the three lower
	coefficients of $D_a,N_a$, and the identity for the limiting
	profile in Lemma~\ref{diag}. The leading coefficients displayed
	there are outputs of the same calculation.
	
	For the equatorial test the metric is
	$g+s h_d+s^2h^{(2)}_{dd}$. The $K$-axis is $q_2$ up to sign and
	the $J$-axis is $q_3$. Write $D_h$ for the first block determinant,
	$N_h=r^T\operatorname{adj}(H_{\rm block})r$,
	and $Q_d$ for the raw coefficient of $s^2$ in the zero-plane
	curvature numerator. The identity to verify is $2D_hQ_d-N_h=0$.
	
	Let $D=\det(I+tP)$ and $E=1+2t$. The curvature coefficients
	of $1,s,s^2$, with common denominators $D^4,D^5,D^6E$,
	have numerator degrees in $t$ at most $13,16,20$, respectively.
	For these bounds, the inverse background metric has degree at
	most one. The coefficient of $s$ in the inverse is
	$-K_{e_x}\odot J_{e_z}$ in contravariant notation, independent of
	$t$. The coefficient of $s^2$ in the inverse has denominator
	$DE$ and numerator degree at most four by the inverse
	expansion. A spatial derivative multiplies a denominator by
	at most one additional $D$ and increases its numerator degree
	by at most three. Applying these bounds in the curvature
	formula gives the stated degrees.
	
	It follows that $2D_hQ_d-N_h$ has common denominator $D^{14}E$
	and numerator degree at most $46$. The denominator has value
	one at zero. The verifier checks every Taylor coefficient
	through $t^{46}$ exactly, proving the rational identity.
	At a generic point $D_h>0$ by (H1), so $V_{dd}=0$ in the
	equatorial test. Extension gives the result along the full
	lifted torus.


\begin{thebibliography}{BDS73}
		
		\bibitem[BE]{BE}
		M.~Berger and D.~Ebin,
		\emph{Some decompositions of the space of symmetric tensors on a Riemannian manifold},
		J.~Differential Geom. \textbf{3} (1969), 379--392.
		\href{https://doi.org/10.4310/jdg/1214429060}{doi:10.4310/jdg/1214429060}.
		
		\bibitem[B]{B}
		J.-P.~Bourguignon,
		\emph{Some constructions related to H.~Hopf's conjecture on product manifolds},
		in \emph{Differential Geometry} (Stanford, 1973), Part~1,
		Proc. Sympos. Pure Math. \textbf{27}, Amer. Math. Soc., 1975, 33--37.
		\href{https://doi.org/10.1090/pspum/027.1/9936}{doi:10.1090/pspum/027.1/9936}.
		
		\bibitem[BDS]{BDS}
		J.-P.~Bourguignon, A.~Deschamps, and P.~Sentenac,
		\emph{Conjecture de H.~Hopf sur les produits de vari\'et\'es},
		Ann. Sci. \'Ecole Norm. Sup. (4) \textbf{5} (1972), no.~2, 277--302.
		\href{https://doi.org/10.24033/asens.1229}{doi:10.24033/asens.1229}.
		
		\bibitem[BDS73]{BDS73}
		J.-P.~Bourguignon, A.~Deschamps, and P.~Sentenac,
		\emph{Quelques variations particuli\`eres d'un produit de m\'etriques},
		Ann. Sci. \'Ecole Norm. Sup. (4) \textbf{6} (1973), no.~1, 1--16.
		\href{https://doi.org/10.24033/asens.1240}{doi:10.24033/asens.1240}.
		
		\bibitem[BH]{BH}
		S.~Brendle and P.-K.~Hung,
		\emph{A metric on $S^2\times S^2$ with positive sectional curvature}.
		\href{https://arxiv.org/abs/2608.19068v2}{arXiv:2608.19068v2}.
		
		\bibitem[Eb]{Eb}
		D.~Ebin,
		\emph{The manifold of Riemannian metrics},
		Proc. Sympos. Pure Math. \textbf{15}, Amer. Math. Soc., 1970, 11--40.
		\href{https://doi.org/10.1090/pspum/015/0267604}{doi:10.1090/pspum/015/0267604}.
		
		\bibitem[HK]{HK}
		W.-Y.~Hsiang and B.~Kleiner,
		\emph{On the topology of positively curved $4$-manifolds with symmetry},
		J.~Differential Geom. \textbf{29} (1989), no.~3, 615--621.
		\href{https://doi.org/10.4310/jdg/1214443064}{doi:10.4310/jdg/1214443064}.
		
		\bibitem[O]{O}
		S.~Orshanskiy,
		\emph{A PL-manifold of nonnegative curvature homeomorphic to $S^2\times S^2$ is a direct metric product},
		Proc. Amer. Math. Soc. \textbf{139} (2011), no.~12, 4475--4486.
		\href{https://doi.org/10.1090/S0002-9939-2011-10861-X}{doi:10.1090/S0002-9939-2011-10861-X}.
		
		\bibitem[St]{St}
		M.~Strake,
		\emph{Curvature increasing metric variations},
		Math. Ann. \textbf{276} (1987), 633--641.
		\href{https://doi.org/10.1007/BF01456991}{doi:10.1007/BF01456991}.
		
		\bibitem[Z]{Z}
		W.~Ziller,
		\emph{On M.~M\"uter's Ph.D.~thesis on Cheeger deformations}.
		\href{https://arxiv.org/abs/0909.0161}{arXiv:0909.0161}.
		
	\end{thebibliography}
\end{document}